\documentclass{amsart}
\usepackage[margin=0.8in]{geometry}
\usepackage{amsmath,amssymb,amsthm,mathtools}
\usepackage[colorlinks=true,linkcolor=red,citecolor=blue,urlcolor=blue]{hyperref}
\mathtoolsset{showonlyrefs}
\hypersetup{pdftitle={The numerical radius power inequality: the fractional conjecture and a complete characterization of the exponents},pdfauthor={Y. Ren and Mohammad Sababheh}}
\newtheorem{theorem}{Theorem}[section]

\newtheorem{lemma}[theorem]{Lemma}
\newtheorem{corollary}[theorem]{Corollary}
\theoremstyle{remark}
\newtheorem{remark}[theorem]{Remark}
\newtheorem{example}[theorem]{Example}
\newcommand{\B}{\mathcal{B}(\mathcal{H})}
\newcommand{\w}{\omega}
\newcommand{\norm}[1]{\left\|#1\right\|}
\newcommand{\ip}[2]{\left\langle #1,#2\right\rangle}
\newcommand{\abs}[1]{\left|#1\right|}
\allowdisplaybreaks[2]

\title[The numerical radius power inequality]{The numerical radius power inequality: the fractional conjecture and a complete characterization of the exponents}
\author{Y. Ren}
\address{School of Mathematics and Statistics, Zhoukou Normal University, Zhoukou, China}
\email{yonghuiren1992@163.com}
\author{Mohammad Sababheh}
\address{Program of Mathematics, Abdullah Al Salem University, Khaldiya, Kuwait City, Kuwait}
\address{Department of Basic Sciences, Princess Sumaya University for Technology, Amman, Jordan}
\email{sababheh@yahoo.com}
\begin{document}
\begin{abstract}
In this paper, we settle a conjecture concerning the numerical radius of fractional powers of accretive matrices. Let $A$ be a bounded linear operator on a nonzero complex Hilbert space with numerical radius $\w(A)=\sup_{\norm{x}=1}|\ip{Ax}{x}|$. We show that if $\operatorname{Re}A=(A+A^*)/2\geq0$, then $\w(A^t)\geq\w(A)^t$ for $0<t\leq1$. This settles the remaining case $1/2<t<1$ and extends the result for $0<t\leq1/2$ from strictly accretive matrices to bounded accretive operators, including noninvertible ones. An estimate for the second-order remainder of $z^t$ at $1$ gives strict inequality for $0<t<1$ whenever the spectral radius of $A$ is smaller than $\w(A)$. We then consider principal powers under the sole assumption that the spectrum of $A$ is disjoint from $(-\infty,0]$. We show that $\w(A^t)\geq\w(A)^t$ holds for all such operators if and only if $t\leq0$ or $t=1/k$ for a positive integer $k$. The opposite inequality holds for all such operators if and only if $t$ is a nonnegative integer. In fact, we determine all possible values of $\w(A^t)/\w(A)^t$ for each real $t$, even for matrices whose spectrum consists of $1$ alone. For $t<0$, we further show that $\w(A^t)=\w(A)^t$ if and only if $A$ is a positive multiple of a unitary operator.
\end{abstract}
\maketitle

\section{Introduction}

Let $\B$ denote the algebra of all bounded linear operators on a nonzero complex Hilbert space $\mathcal{H}$, whose inner product $\langle\cdot,\cdot\rangle$ is linear in the first variable. For $A\in\B$, we denote by $A^*$, $\norm{A}$, $\sigma(A)$ and $\rho(A)$ the adjoint, operator norm, spectrum and spectral radius of $A$, respectively. We denote the identity operator by $I$ and the set of positive integers by $\mathbb N$. The numerical range and the numerical radius of $A$ are defined by
\[
 W(A)=\{\ip{Ax}{x}:x\in\mathcal{H},\ \norm{x}=1\}
 \quad\text{and}\quad
 \w(A)=\sup_{\norm{x}=1}\abs{\ip{Ax}{x}}.
\]
It is well known that
\[
 \rho(A)\leq\w(A),\qquad \frac12\norm{A}\leq\w(A)\leq\norm{A}.
\]
We recall that $\w$ is a norm on $\B$ and satisfies the power inequality \cite{CL,Pearcy}
\begin{equation}\label{eq:classical}
 \w(A^k)\leq\w(A)^k,\qquad k=1,2,\ldots.
\end{equation}

The real and imaginary parts of $A$ are denoted by $\operatorname{Re}A=(A+A^*)/2$ and $\operatorname{Im}A=(A-A^*)/(2i)$, respectively. We say that $A$ is accretive if $\operatorname{Re}A\geq0$, and strictly accretive if $\operatorname{Re}A\geq\delta I$ for some $\delta>0$. We refer the reader to \cite{BKS,Drury,Johnson,LRS} for results concerning accretive matrices and their powers, and to \cite{ASK,MS} for related numerical radius inequalities.

If $A\in\B$ satisfies
\begin{equation}\label{eq:cut}
 \sigma(A)\cap(-\infty,0]=\varnothing,
\end{equation}
we define $A^t$ for $t\in\mathbb R$ by the holomorphic functional calculus, using $z^t=\exp(t\operatorname{Log}z)$, where $\operatorname{Log}$ is the principal logarithm. In particular, $(A^{1/k})^k=A$ for $k\in\mathbb N$. Applying \eqref{eq:classical} to $A^{1/k}$, we obtain
\begin{equation}\label{eq:reciprocal}
 \w(A^{1/k})\geq\w(A)^{1/k},\qquad k\in\mathbb N.
\end{equation}
In \cite[Proposition 1.2 and Conjecture 1.3]{AS}, \eqref{eq:reciprocal} was observed for strictly accretive matrices and the following conjecture was proposed. If $A$ is a strictly accretive matrix, then
\begin{equation}\label{eq:conj}
 \w(A^t)\geq\w(A)^t,\qquad -1<t<1.
\end{equation}
In \cite{AS}, \eqref{eq:conj} was proved for $|t|\leq1/2$, and also for $0<t<1$ if $A$ is accretive-dissipative, that is, if both $\operatorname{Re}A$ and $\operatorname{Im}A$ are positive definite.

We notice that for $t<0$, \eqref{eq:cut} alone implies
\begin{equation}\label{eq:negative}
 \w(A^t)\geq\rho(A^t)=\max_{\lambda\in\sigma(A)}|\lambda|^t
 \geq\w(A)^t,
\end{equation}
by the spectral mapping theorem and the fact that $|\lambda|\leq\w(A)$ for $\lambda\in\sigma(A)$. For negative integral powers, invertibility suffices \cite{CL}. Thus, the remaining case of \eqref{eq:conj} is $1/2<t<1$.

We recall how the inequality was proved in \cite{AS} for $0<t\leq1/2$. For $0<\alpha\leq\pi/2$, let
\[
 \mathcal S_\alpha=\{re^{i\theta}: r\geq0,\ |\theta|\leq\alpha\}.
\]
For a strictly accretive matrix $A$, we have $W(A)\subseteq\mathcal S_\alpha$ for some $\alpha<\pi/2$. Consequently, $W(A^s)\subseteq\mathcal S_{s\alpha}$ for $0<s<1$ by \cite[Lemma 2.2]{AS}. See also \cite{Drury,Johnson,Kato,LRS} and, for the corresponding inclusion for operators, \cite[Lemma 5.11]{PT}. In particular, $C=e^{i\pi/4}A^{1/2}$ is accretive-dissipative. Since $C^{2t}=e^{i\pi t/2}A^t$, the result in \cite{AS} for accretive-dissipative matrices and \eqref{eq:reciprocal} imply
\begin{equation}\label{eq:oldmethod}
 \w(A^t)=\w(C^{2t})\geq\w(C)^{2t}
 =\w(A^{1/2})^{2t}\geq\w(A)^t,\qquad 0<t<1/2.
\end{equation}
The case $t=1/2$ follows from \eqref{eq:reciprocal}. If $1/2<t<1$, then $2t>1$, and the first inequality in \eqref{eq:oldmethod} is no longer justified by that result. More generally, choose $\pi/(4t)<\theta<\pi/2$ and let $A=\operatorname{diag}(e^{i\theta},e^{-i\theta})$. For $t\leq s\leq1$, the angular separation of the eigenvalues of $A^s$ is $2s\theta>\pi/2$. Hence no rotation of $A^s$ is accretive-dissipative for any such $s$.

In Theorem~\ref{thm:main}, we prove \eqref{eq:conj} for $1/2<t<1$ and extend the matrix result on the whole interval $0<t\leq1/2$ to bounded accretive operators on an arbitrary complex Hilbert space. Neither invertibility nor strict accretivity is needed for these positive powers. We also show that $t\mapsto\w(A^t)^{1/t}$ is nonincreasing on $(0,1]$.

In view of \eqref{eq:reciprocal} and \eqref{eq:negative}, it is natural to ask for which real numbers $t$ the assumption \eqref{eq:cut} alone implies $\w(A^t)\geq\w(A)^t$. We show in Theorem~\ref{thm:spectral} that the only positive exponents are $1/k$, $k\in\mathbb N$. For every other positive exponent, the quotient $\w(A^t)/\w(A)^t$ can be arbitrarily small even if $\sigma(A)=\{1\}$. For the opposite inequality, the exponents are precisely the nonnegative integers. In fact, if $t>0$ and neither $t$ nor $1/t$ is an integer, the quotient assumes every positive value. In Theorem~\ref{thm:negative}, we characterize equality in \eqref{eq:negative} for each $t<0$.

Before presenting our approach, we summarize the numerical
radius power inequalities discussed in this paper in the
following table, where $k\in\mathbb N$.
\[
\renewcommand{\arraystretch}{1.5}
\begin{array}{c|l|c}
	\text{Exponent}
	& \text{Condition on } A
	& \text{Power inequality}\\ \hline
	t=0
	& A\ne0
	& \omega(A^t)=\omega(A)^t\\
	t=1
	& \text{None}
	& \omega(A^t)=\omega(A)^t\\
	t=k,\ k\geq2
	& \text{None}
	& \omega(A^t)\leq\omega(A)^t\\
	t=-k,\ k\geq1
	& A\text{ invertible}
	& \omega(A^t)\geq\omega(A)^t\\
	t<0
	& \sigma(A)\cap(-\infty,0]=\varnothing
	& \omega(A^t)\geq\omega(A)^t\\
	t=1/k,\ k\geq2
	& \sigma(A)\cap(-\infty,0]=\varnothing
	& \omega(A^t)\geq\omega(A)^t\\
	0<t<1
	& \operatorname{Re}A\geq0
	& \omega(A^t)\geq\omega(A)^t\\
	t>1
	& \text{Assumptions of Corollary~\ref{cor:large}}
	& \omega(A^t)\leq\omega(A)^t\\
	t>0,\ t,1/t\notin\mathbb N
	& \sigma(A)\cap(-\infty,0]=\varnothing
	& \text{Neither holds universally}
\end{array}
\]
The first six lines follow from known results and the
observations made above. The seventh line is the subject
of Theorem~\ref{thm:main}, which settles the fractional
power conjecture in the setting of bounded accretive
operators on a Hilbert space. The last two lines concern
the inequalities for the remaining exponents.

More precisely, in Theorem~\ref{thm:spectral}, we determine
all possible values of the quotient
$\omega(A^t)/\omega(A)^t$ under the spectral condition
\eqref{eq:cut}. In particular, if $t>0$ and
$t,1/t\notin\mathbb N$, we show that
\[
\left\{
\frac{\omega(A^t)}{\omega(A)^t}:
A\in\mathcal B(\mathcal H),\
\sigma(A)=\{1\}
\right\}=(0,\infty),
\]
where $\mathcal H$ ranges over all nonzero complex Hilbert
spaces. Finally, in Theorem~\ref{thm:negative}, we
characterize equality for every negative real exponent.


To explain our approach, let $A$ be a strictly accretive matrix, $r=\w(A)$, and choose a unit vector $x$ and $\gamma\in(-\pi/2,\pi/2)$ such that $\ip{Ax}{x}=re^{i\gamma}$. If $B=r^{-1}e^{-i\gamma}A$, then
\[
 \w(B)=1,\qquad \ip{Bx}{x}=1,\qquad -I\leq\operatorname{Re}B\leq I.
\]
Since $A$ is strictly accretive and $|\gamma|<\pi/2$, the spectrum of $B$ avoids $(-\infty,0]$ and $B^t=r^{-t}e^{-it\gamma}A^t$. In general, $B$ is not accretive. For example, if $A=\operatorname{diag}(1+2i,1-2i)$ and $\gamma=\arg(1+2i)$, then $\operatorname{Re}(e^{-i\gamma}A)$ has a negative eigenvalue $-3/\sqrt5$. Consequently, the real-part inequality $\operatorname{Re}(D^t)\geq(\operatorname{Re}D)^t$, valid for strictly accretive $D$ and $0<t<1$ (see \cite{AS}), cannot be applied to $B$.

Instead, we use the fact that $(\operatorname{Re}B)x=x$, so that $(B^*-I)x=-(B-I)x$. For $0<t<1$, define
\begin{equation}\label{eq:h}
 h_t(z)=\frac{1+t(z-1)-z^t}{(z-1)^2},\qquad
 z\in\mathbb{C}\setminus(-\infty,0],\quad z\ne1,\qquad h_t(1)=\frac{t(1-t)}2,
\end{equation}
where $z^t$ denotes the principal power. Since
\[
 B^t=I+t(B-I)-(B-I)h_t(B)(B-I),
\]
we have, with $y=(B-I)x$,
\begin{equation}\label{eq:remainder}
 \ip{B^tx}{x}=1+\ip{h_t(B)y}{y}.
\end{equation}
Although $B$ need not be accretive, its principal square root is accretive by Lemma~\ref{lem:rotation} below. We will show that
\[
 \operatorname{Re} B^{1/2}\geq0,\quad \operatorname{Re} B\geq-I
 \quad\Longrightarrow\quad \operatorname{Re}h_t(B)\geq0,
 \qquad \frac12\leq t<1,
\]
when the principal powers are defined by holomorphic functional calculus. In view of \eqref{eq:remainder}, this gives $\w(B^t)\geq1=\w(B)^t$, and hence \eqref{eq:conj} for $1/2\leq t<1$. For general accretive operators, we work directly with a rotated square root and a sequence of unit vectors approximating the numerical radius. This avoids any assumption of invertibility or attainment. Repeated square roots then give the result for $0<t<1/2$.

We recall the following facts about fractional powers of accretive operators \cite{Bal,Kato}.

\begin{lemma}\label{lem:powers}
Let $C\in\B$ be accretive and let $0<s<1$. Then the fractional power $C^s$ is defined by the norm-convergent integral
\begin{equation}\label{eq:powerint}
 C^s=\frac{\sin(\pi s)}{\pi}\int_0^\infty u^{s-1}C(uI+C)^{-1}\,du.
\end{equation}
It agrees with the principal holomorphic power when $C$ is invertible. Moreover, $C^s$ is accretive, the map $C\mapsto C^s$ is norm continuous on the set of accretive operators, and
\begin{equation}\label{eq:compose}
 (C^s)^v=C^{sv},\qquad 0<v\leq1.
\end{equation}
\end{lemma}
\begin{proof}
If $\operatorname{Re}D\geq\delta I$ for $D\in\B$ and $\delta>0$, then both $D$ and $D^*$ are bounded below by $\delta$. Hence $D$ is invertible with $\norm{D^{-1}}\leq1/\delta$. Applying this to $D=uI+C$, we have
\[
 \norm{C(uI+C)^{-1}}\leq\min\{2,\norm{C}/u\}.
\]
This gives norm convergence in \eqref{eq:powerint}. For an invertible accretive operator, \eqref{eq:powerint} follows from the corresponding scalar formula on $\mathbb{C}\setminus(-\infty,0]$ by the functional calculus. Further,
\begin{equation}\label{eq:cr}
 \operatorname{Re}\big(C(uI+C)^{-1}\big)
 =(uI+C)^{-*}(C^*C+u\operatorname{Re}C)(uI+C)^{-1}\geq0,
\end{equation}
where $D^{-*}=(D^{-1})^*$ for an invertible $D$. Thus $C^s$ is accretive.

If a sequence of accretive operators $C_j$ converges in norm to $C$, the resolvent identity gives convergence of the integrands in norm for each $u>0$. Since $(\norm{C_j})$ is bounded, the preceding estimate and dominated convergence yield $\norm{C_j^s-C^s}\to0$. Finally, \eqref{eq:compose} holds by the holomorphic functional calculus for $C+\varepsilon I$, $\varepsilon>0$, and the scalar identity $(z^s)^v=z^{sv}$ for $\operatorname{Re}z>0$. The general case follows by norm continuity. The same argument, using $(z^{1/2})^2=z$, shows that $(C^{1/2})^2=C$.
\end{proof}

For $1<p<2$ and an accretive operator $C$, we write $C^p=CC^{p-1}$, which agrees with the principal power when $C$ is invertible. We also use $C^0=I$ and $C^1=C$. Notice that if $D$ is invertible, then
\begin{equation}\label{eq:inv}
 \operatorname{Re}(D^{-1})=D^{-*}(\operatorname{Re}D)D^{-1}.
\end{equation}
In particular, the inverse of an invertible accretive operator is accretive. For $D\in\B$ we let
\[
 a(D)=\inf_{\norm{x}=1}\ip{(\operatorname{Re}D)x}{x}
 \quad\text{and}\quad
 m(D)=\inf_{\norm{x}=1}\norm{Dx}.
\]
If $\operatorname{Re}D\geq0$ and $D$ is invertible, it follows from \eqref{eq:inv} that
\begin{equation}\label{eq:lowerinverse}
 \operatorname{Re}(D^{-1})\geq\frac{a(D)}{\norm{D}^2}I.
\end{equation}

\section{An inequality for the second-order remainder}

We first prove an operator inequality for the remainder in \eqref{eq:h}. We use the square root $S$ directly to include the case where $S$ is singular.

\begin{lemma}\label{lem:remainder}
Let $S\in\B$ be accretive with $\operatorname{Re}S^2\geq-I$, and let $P=(I+S)^2$. For $1/2\leq t<1$, there exists $G_t(S)\in\B$, commuting with $S$, such that
\begin{align}
 S^{2t}&=I+t(S^2-I)-(S^2-I)G_t(S)(S^2-I),\label{eq:identity}\\
 \operatorname{Re}G_t(S)&\geq(1-t)\operatorname{Re}(P^{-1})
 \geq\frac{(1-t)a(P)}{\norm{P}^2}I\geq0.\label{eq:gineq}
\end{align}
If $\sigma(S)\subset\{z:\operatorname{Re}z>0\}$, then $G_t(S)=h_t(S^2)$, where $h_t$ is given by \eqref{eq:h}.
\end{lemma}

\begin{proof}
Since $S$ is accretive, $I+S$ is invertible and
\begin{equation}\label{eq:rep}
 \operatorname{Re}P=I+2\operatorname{Re}S+\operatorname{Re}S^2
 \geq2\operatorname{Re}S\geq0.
\end{equation}
If $t=1/2$, we let $G_{1/2}(S)=P^{-1}/2$. Then \eqref{eq:identity} follows from
\[
 (S^2-I)P^{-1}(S^2-I)=(S-I)^2,
\]
and \eqref{eq:gineq} follows from \eqref{eq:lowerinverse}. If $\sigma(S)$ lies in the open right half-plane, then $G_{1/2}(S)=h_{1/2}(S^2)$ since $h_{1/2}(z^2)=1/(2(1+z)^2)$ for $\operatorname{Re}z>0$.

Now let $1/2<t<1$ and put $p=2t$ and $c_p=\sin(\pi(p-1))/\pi>0$. For $\operatorname{Re}z>0$ we define
\[
 q_p(z)=\frac{z^p-1-p(z-1)}{(z-1)^2},\qquad
 q_p(1)=\frac{p(p-1)}2.
\]
Using \eqref{eq:powerint} in the scalar case, we have
\[
 z^p=c_p\int_0^\infty u^{p-2}\frac{z^2}{u+z}\,du.
\]
For $u>0$, consider the function $f_u(z)=z^2/(u+z)$. Since $f_u(z)=z-u+u^2/(u+z)$, we obtain
\[
 \frac{f_u(z)-f_u(1)-f_u'(1)(z-1)}{(z-1)^2}
 =\frac{u^2}{(u+1)^2(u+z)}.
\]
The integrands for $z^p$ are locally uniformly integrable in the open right half-plane (of order $u^{p-2}$ at zero and $u^{p-3}$ at infinity). Cauchy's integral formula permits differentiation under the integral. Therefore,
\begin{equation}\label{eq:q}
 q_p(z)=c_p\int_0^\infty\frac{u^p}{(1+u)^2(u+z)}\,du.
\end{equation}
Letting $z\downarrow0$ along the positive real axis in \eqref{eq:q}, we have $q_p(0)=p-1$ by dominated convergence. Hence
\begin{align}
 t-q_p(z)&=1-t+q_p(0)-q_p(z)\notag\\
 &=1-t+c_p\int_0^\infty\frac{u^{p-1}}{(1+u)^2}
 \frac{z}{u+z}\,du.\label{eq:tminus}
\end{align}
Using $\operatorname{Re}z>0$ and $p=2t$, we can write
\[
 \frac{t-q_p(z)}{(1+z)^2}
 =\frac{1+t(z^2-1)-z^p}{(z^2-1)^2}
 =h_t(z^2).
\]
For every accretive $S$, we now define
\begin{equation}\label{eq:G}
 G_t(S)=(1-t)P^{-1}+c_p\int_0^\infty
 \frac{u^{p-1}}{(1+u)^2}P^{-1}S(uI+S)^{-1}\,du.
\end{equation}
Since $\norm{S(uI+S)^{-1}}\leq2$ and $1<p<2$, the integral in \eqref{eq:G} converges in norm. Each of its terms commutes with $S$. If $\sigma(S)$ is in the open right half-plane, the functional calculus and \eqref{eq:tminus} give $G_t(S)=h_t(S^2)$, and \eqref{eq:identity} holds by the definition of $h_t$. For a general accretive $S$, apply this identity to $S+\varepsilon I$, $\varepsilon>0$. Since $(S+\varepsilon I)^{2t}=(S+\varepsilon I)(S+\varepsilon I)^{2t-1}$, Lemma~\ref{lem:powers} gives $(S+\varepsilon I)^{2t}\to S^{2t}$ in norm. Also, $(I+S+\varepsilon I)^{-2}\to P^{-1}$ in norm and $\norm{(S+\varepsilon I)(uI+S+\varepsilon I)^{-1}}\leq2$. By the resolvent identity and dominated convergence in \eqref{eq:G}, $G_t(S+\varepsilon I)\to G_t(S)$ in norm. Thus \eqref{eq:identity} holds in the general case.

It remains to prove \eqref{eq:gineq}. For $u>0$, let
\[
 M_u=(uI+S)P,\qquad F_u=P^{-1}S(uI+S)^{-1}=SM_u^{-1}.
\]
Since $M_u$ is invertible and commutes with $S$, we obtain
\begin{align*}
 M_u^*(\operatorname{Re}F_u)M_u
 &=\operatorname{Re}(S^*M_u)\\
 &=S^*(\operatorname{Re}P)S+u\operatorname{Re}(S^*P)\\
 &=S^*(\operatorname{Re}P)S
 +u\big(S^*(\operatorname{Re}S)S+2S^*S+\operatorname{Re}S\big)
 \geq0,
\end{align*}
where the last inequality follows from \eqref{eq:rep} and $\operatorname{Re}S\geq0$. Therefore, $\operatorname{Re}F_u\geq0$ for every $u>0$. Taking the real part in \eqref{eq:G} gives
\[
 \operatorname{Re}G_t(S)\geq(1-t)\operatorname{Re}(P^{-1}),
\]
and \eqref{eq:gineq} follows from \eqref{eq:lowerinverse}. This completes the proof.
\end{proof}

\begin{remark}\label{rem:sharp}
The condition $t\geq1/2$ in Lemma~\ref{lem:remainder} cannot in general be replaced by $t>0$. Indeed, let $S=\varepsilon+i$, where $\varepsilon>0$. Then $\operatorname{Re}S>0$ and $\operatorname{Re}S^2=\varepsilon^2-1\geq-1$. For $0<t<1/2$, we have
\[
 \lim_{\varepsilon\downarrow0}\operatorname{Re}h_t((\varepsilon+i)^2)
 =\frac{1-2t-\cos(\pi t)}4<0,
\]
where the last inequality follows from the strict concavity of the cosine function on $[0,\pi/2]$. Consequently, $\operatorname{Re}h_t(S^2)<0$ for sufficiently small $\varepsilon>0$.
\end{remark}

In the following lemma, we show that the square root of an accretive operator remains accretive after the rotation needed in the proof of the conjecture.

\begin{lemma}\label{lem:rotation}
Let $C\in\B$ be accretive and $|\gamma|\leq\pi/2$. If $S=e^{-i\gamma/2}C^{1/2}$, then $S$ is accretive and
\begin{equation}\label{eq:rotate}
 S^2=e^{-i\gamma}C,\qquad S^{2t}=e^{-it\gamma}C^t,\qquad \frac12\leq t<1.
\end{equation}
\end{lemma}
\begin{proof}
Let $U=\operatorname{Re}C^{1/2}$ and $V=\operatorname{Im}C^{1/2}$. By Lemma~\ref{lem:powers}, $U\geq0$ and $(C^{1/2})^2=C$. Thus
\[
 U^2-V^2=\operatorname{Re}C\geq0.
\]
By the operator monotonicity of the square root \cite[Proposition V.1.8]{Bhatia}, we have $|V|=(V^2)^{1/2}\leq U$. Indeed, for $u>0$,
\[
 V^2(uI+V^2)^{-1}=I-u(uI+V^2)^{-1}
 \leq I-u(uI+U^2)^{-1}=U^2(uI+U^2)^{-1},
\]
and the assertion follows from \eqref{eq:powerint} with $s=1/2$. Thus $-U\leq V\leq U$. Hence
\begin{equation}\label{eq:rotlower}
 \operatorname{Re}S=\cos(\gamma/2)U+\sin(\gamma/2)V
 \geq\big(\cos(\gamma/2)-|\sin(\gamma/2)|\big)U\geq0.
\end{equation}
The first equality in \eqref{eq:rotate} follows from Lemma~\ref{lem:powers}. If $C$ is strictly accretive, then for $\operatorname{Re}z>0$, the scalar $e^{-i\gamma/2}z^{1/2}$ is in the open right half-plane and
\[
 (e^{-i\gamma/2}z^{1/2})^{2t}=e^{-it\gamma}z^t.
\]
The functional calculus gives the second equality in \eqref{eq:rotate}. In the general case, put $S_\varepsilon=e^{-i\gamma/2}(C+\varepsilon I)^{1/2}$. By \eqref{eq:rotlower}, $S_\varepsilon$ is accretive, and by Lemma~\ref{lem:powers}, $S_\varepsilon\to S$ in norm. For $t>1/2$, the same lemma gives $S_\varepsilon^{2t}=S_\varepsilon S_\varepsilon^{2t-1}\to S^{2t}$ and $(C+\varepsilon I)^t\to C^t$. The case $t=1/2$ is immediate. Letting $\varepsilon\downarrow0$ proves \eqref{eq:rotate}.
\end{proof}

\section{The numerical radius of fractional powers}

Using the previous lemmas, we prove a quantitative reverse of the power inequality for exponents in $[1/2,1)$.

\begin{theorem}\label{thm:quant}
Let $A\in\B$ be a nonzero accretive operator and let $1/2\leq t<1$. Put $r=\w(A)$, and choose $\gamma\in[-\pi/2,\pi/2]$ such that $re^{i\gamma}\in\overline{W(A)}$. Let
\[
 B=r^{-1}e^{-i\gamma}A,\qquad S=e^{-i\gamma/2}(r^{-1}A)^{1/2},
 \qquad P=(I+S)^2.
\]
Then
\begin{equation}\label{eq:quant}
 \w(A^t)\geq r^t\left(1+\frac{(1-t)a(P)}{\norm{P}^2}m(B-I)^2\right).
\end{equation}
Furthermore, if $\ip{Bx}{x}=1$ for some unit vector $x\in\mathcal{H}$, then
\begin{equation}\label{eq:point}
 \w(A^t)\geq r^t\left(1+\frac{(1-t)a(P)}{\norm{P}^2}\norm{(B-I)x}^2\right).
\end{equation}
If $\rho(A)<r$, the second term in the parentheses in \eqref{eq:quant} is positive.
\end{theorem}

\begin{proof}
Since $\overline{W(A)}$ is a compact subset of the closed right half-plane, such a $\gamma$ exists. Since $r>0$, $(r^{-1}A)^t=r^{-t}A^t$ (by the functional calculus for $A+\varepsilon I$ and Lemma~\ref{lem:powers}). By Lemma~\ref{lem:rotation}, $S$ is accretive, $S^2=B$ and
\[
 S^{2t}=r^{-t}e^{-it\gamma}A^t.
\]
Also $\w(B)=1$, so $-I\leq H\leq I$, where $H=\operatorname{Re}B$. In particular, $S$ satisfies the assumptions of Lemma~\ref{lem:remainder}.

Let $(x_j)$ be a sequence of unit vectors in $\mathcal H$ such that $\ip{Bx_j}{x_j}\to1$. Since $I-H\geq0$, we have
\[
 \norm{(I-H)x_j}^2\leq\norm{I-H}\ip{(I-H)x_j}{x_j}\longrightarrow0.
\]
If $y_j=(B-I)x_j$, then $(B^*-I)x_j=-y_j+2(H-I)x_j$ and
$\ip{y_j}{x_j}\to0$. By \eqref{eq:identity},
\begin{align*}
 \ip{S^{2t}x_j}{x_j}
 &=1+t\ip{y_j}{x_j}-\ip{G_t(S)y_j}{(B^*-I)x_j}\\
 &=1+t\ip{y_j}{x_j}+\ip{G_t(S)y_j}{y_j}
 -2\ip{G_t(S)y_j}{(H-I)x_j}.
\end{align*}
The sequence $(y_j)$ is bounded, and hence Lemma~\ref{lem:remainder} implies
\begin{align*}
 r^{-t}\w(A^t)
 &=\w(S^{2t})\geq\operatorname{Re}\ip{S^{2t}x_j}{x_j}\\
 &=1+\ip{(\operatorname{Re}G_t(S))y_j}{y_j}+o(1)\\
 &\geq1+\frac{(1-t)a(P)}{\norm{P}^2}\norm{y_j}^2+o(1)\\
 &\geq1+\frac{(1-t)a(P)}{\norm{P}^2}m(B-I)^2+o(1).
\end{align*}
Letting $j\to\infty$ proves \eqref{eq:quant}. If $\ip{Bx}{x}=1$, then $(H-I)x=0$, so the same computation with $x$ in place of $x_j$ gives \eqref{eq:point}.

We now assume that $\rho(A)<r$. Since $\rho(B)<1$, the operator $B-I$ is invertible and $m(B-I)>0$. We claim that $|\gamma|<\pi/2$. In fact, if $re^{i\gamma}=\pm ir$, there exist unit vectors $z_j$ such that $\ip{Az_j}{z_j}\to\pm ir$. From $\operatorname{Re}A\geq0$ and $rI\mp\operatorname{Im}A\geq0$, it follows that
\[
 \norm{(\operatorname{Re}A)z_j}\to0,\qquad
 \norm{(\operatorname{Im}A\mp rI)z_j}\to0.
\]
Consequently, $\norm{(A\mp irI)z_j}\to0$ and $\pm ir\in\sigma(A)$, contradicting $\rho(A)<r$.

Let $U=\operatorname{Re}(r^{-1}A)^{1/2}$, $V=\operatorname{Im}(r^{-1}A)^{1/2}$, $M=\norm{U}$ and $c=\cos(\gamma/2)-|\sin(\gamma/2)|>0$. As in the proof of Lemma~\ref{lem:rotation}, we have $V^2\leq U^2$ and $\operatorname{Re}S\geq cU$. Thus
\[
 \max\{\norm{Sx},\norm{S^*x}\}\leq\norm{Ux}+\norm{Vx}
 \leq2\norm{Ux},\qquad x\in\mathcal H.
\]
For any unit vector $x$, we have
\[
 \abs{\ip{Bx}{x}}=\abs{\ip{Sx}{S^*x}}
 \leq4\norm{Ux}^2\leq4M\ip{Ux}{x}.
\]
It follows that
\[
 \operatorname{Re}P=I+2\operatorname{Re}S+\operatorname{Re}B
 \geq I-4MU.
\]
On the other hand, $\operatorname{Re}B\geq-I$ implies $\operatorname{Re}P\geq2cU$. Taking a convex combination of these two inequalities, we obtain
\[
 \operatorname{Re}P
 \geq\frac{2c}{2c+4M}(I-4MU)
 +\frac{4M}{2c+4M}(2cU)=\frac{2c}{2c+4M}I.
\]
Hence $a(P)>0$, as required.
\end{proof}

The following theorem settles Conjecture 1.3 of \cite{AS}, including its extension to bounded accretive operators.

\begin{theorem}\label{thm:main}
Let $A\in\B$ be accretive. Then
\begin{equation}\label{eq:main}
 \w(A^t)\geq\w(A)^t,\qquad 0<t\leq1.
\end{equation}
If $\rho(A)<\w(A)$, the inequality is strict for $0<t<1$. If $A$ is invertible, then $\w(A^t)\geq\w(A)^t$ also holds for every $t\leq0$.
\end{theorem}

\begin{proof}
The case $A=0$ is immediate for positive $t$. By Theorem~\ref{thm:quant}, \eqref{eq:main} holds for $1/2\leq t<1$, with strict inequality when $\rho(A)<\w(A)$. If $0<t<1/2$, choose an integer $k\geq1$ such that $s=2^kt\in[1/2,1)$. Repeated applications of the case $t=1/2$, together with Lemma~\ref{lem:powers}, give
\[
 \w(A^{2^{-k}})\geq\w(A^{2^{-(k-1)}})^{1/2}
 \geq\cdots\geq\w(A)^{2^{-k}}.
\]
In particular, if $\rho(A)<\w(A)$, then the last inequality (arising from $\w(A^{1/2})>\w(A)^{1/2}$) is strict. Using the exponent $s$ and Lemma~\ref{lem:powers}, we obtain
\[
 \w(A^t)=\w((A^{2^{-k}})^s)
 \geq\w(A^{2^{-k}})^s\geq\w(A)^t.
\]
This proves \eqref{eq:main} and the strictness assertion for $0<t<1$. Equality holds for $t=1$. If $A$ is invertible, then $A^0=I$ and $\sigma(A)\subseteq\overline{W(A)}$ implies \eqref{eq:cut} by accretivity. Hence \eqref{eq:negative} applies for $t<0$.
\end{proof}

For a nonzero accretive operator, Theorem~\ref{thm:main} shows that $\w(A^t)^{1/t}\geq\w(A)$ for $0<t<1$. The next result gives a monotonicity property for these quantities.

\begin{corollary}\label{cor:profile}
Let $A\in\B$ be accretive. Then the function
\[
 (0,1]\ni t\longmapsto\w(A^t)^{1/t}
\]
is nonincreasing. If $\rho(A)<\w(A)$, this function is strictly decreasing.
\end{corollary}
\begin{proof}
For $0<s<t\leq1$, Lemma~\ref{lem:powers} and Theorem~\ref{thm:main} imply
\[
 \w(A^s)=\w((A^t)^{s/t})\geq\w(A^t)^{s/t},
\]
which gives the desired monotonicity. To prove the strictness assertion, we notice that $\rho(A^t)=\rho(A)^t$. Indeed, for $\varepsilon>0$ this equality holds with $A+\varepsilon I$ in place of $A$ by spectral mapping. Since $\sigma(A+\varepsilon I)=\varepsilon+\sigma(A)$, we have $\rho(A+\varepsilon I)\to\rho(A)$. Moreover, $(A+\varepsilon I)^t$ commutes with $A^t$ by the integral representation in Lemma~\ref{lem:powers} and converges in norm to $A^t$. The inequality $|\rho(X)-\rho(Y)|\leq\norm{X-Y}$ for commuting operators $X,Y\in\B$ follows from subadditivity of the spectral radius for commuting operators. Hence
\[
 \rho(A^t)=\lim_{\varepsilon\downarrow0}\rho((A+\varepsilon I)^t)
 =\lim_{\varepsilon\downarrow0}\rho(A+\varepsilon I)^t=\rho(A)^t.
\]
Thus, when $\rho(A)<\w(A)$,
\[
 \rho(A^t)=\rho(A)^t<\w(A)^t\leq\w(A^t).
\]
The strict version of Theorem~\ref{thm:main}, applied to $A^t$ with exponent $s/t$, completes the proof.
\end{proof}

\begin{remark}
The constant $1$ in \eqref{eq:main} is best possible, as seen by taking $A$ to be a positive scalar multiple of $I$. For $0<t<1$, $\rho(A)=\w(A)$ is necessary but not sufficient for equality. To see this, let
\[
 J=\begin{pmatrix}1&c\\0&1\end{pmatrix},\qquad
 A=(1+c/2)\oplus J,\qquad 0<c<2.
\]
Since $\w(J-I)=c/2$, with $\ip{(J-I)x}{x}=c/2$ for $x=(1,1)^{\mathsf T}/\sqrt2$, we have $\w(J)=1+c/2$. Thus $A$ is strictly accretive and $\rho(A)=\w(A)=1+c/2$. However, $J^t=I+t(J-I)$, so
\[
 \w(A^t)\geq\w(J^t)=1+tc/2>(1+c/2)^t,\qquad 0<t<1.
\]
On the other hand, if $c=1/2$ and $A=2\oplus J$, then $\w(A)=2$ and
\[
 \w(A^t)=\max\{2^t,1+t/4\}=2^t,\qquad 0<t<1,
\]
where $2^t\geq1+t\log 2>1+t/4$. Thus equality can hold for a nonnormal strictly accretive matrix.
\end{remark}

Applying Theorem~\ref{thm:main} to $A^t$ gives the following sufficient condition for $t>1$.

\begin{corollary}\label{cor:large}
Let $A\in\B$ be invertible and accretive, and let $t>1$. If $A^t$ is accretive and
\[
 |t\arg\lambda|<\pi,\qquad \lambda\in\sigma(A),
\]
where $\arg\lambda$ denotes the principal argument of $\lambda$, then
\begin{equation}\label{eq:large}
 \w(A^t)\leq\w(A)^t.
\end{equation}
In particular, when $1<t<2$, the assumption on the arguments is automatic.
\end{corollary}
\begin{proof}
Since $A$ is invertible, the stated condition ensures that $z^t$ avoids $(-\infty,0]$ for $z$ in a neighborhood of $\sigma(A)$, and that $(z^t)^{1/t}=z$ on this neighborhood. By the functional calculus, $(A^t)^{1/t}=A$. Since $A^t$ is accretive, Theorem~\ref{thm:main} implies
\[
 \w(A)=\w((A^t)^{1/t})\geq\w(A^t)^{1/t},
\]
which gives \eqref{eq:large}. For $1<t<2$, the spectral condition follows from $|\arg\lambda|\leq\pi/2$.
\end{proof}

The identity $(A^t)^{1/t}=A$ used in the proof of Corollary~\ref{cor:large} may fail for $t>2$. For example, for the strictly accretive operator $A=e^{2\pi i/5}I$ we have $A^5=I$, but $(A^5)^{1/5}=I\ne A$. 

\section{The exponents under a spectral condition}\label{sec:spectral}

We now consider both power inequalities under the sole assumption \eqref{eq:cut}. The following result gives the exponents and, more precisely, the range of the quotient of the two sides.

\begin{theorem}\label{thm:spectral}
Let $t\in\mathbb R$ and let $\mathcal H$ be an arbitrary nonzero complex Hilbert space. For $A\in\B$ with $\sigma(A)\cap(-\infty,0]=\varnothing$, put
\[
 R_t(A)=\frac{\w(A^t)}{\w(A)^t},
\]
where $A^t$ is the principal power. Then
\begin{align*}
 \w(A^t)\geq\w(A)^t\ \text{for all such }(\mathcal H,A)
 &\quad\Longleftrightarrow\quad t\leq0\ \text{or}\ t=1/k,\quad k\in\mathbb N,\\
 \w(A^t)\leq\w(A)^t\ \text{for all such }(\mathcal H,A)
 &\quad\Longleftrightarrow\quad t\in\{0,1,2,\ldots\}.
\end{align*}
More precisely, the set $\mathcal R_t$ of values of $R_t(A)$ over all such $A$ and all dimensions is given by
\begin{equation}\label{eq:range}
 \mathcal R_t=
 \begin{cases}
 \{1\},&t=0,1,\\
 [1,\infty),&t<0\ \text{or}\ t=1/k,\quad k=2,3,\ldots,\\
 (0,1],&t=2,3,\ldots,\\
 (0,\infty),&\text{otherwise}.
 \end{cases}
\end{equation}
The range is unchanged if one considers only matrices with $\sigma(A)=\{1\}$ and allows all matrix sizes. It is also unchanged on any fixed infinite-dimensional Hilbert space.
\end{theorem}

\begin{proof}
Clearly, $R_t(A)>0$ and $R_0(A)=R_1(A)=1$. Also, $R_t(I)=1$ for all $t$. By \eqref{eq:classical}, \eqref{eq:reciprocal} and \eqref{eq:negative}, we have
\[
 R_k(A)\leq1,\qquad R_{1/k}(A)\geq1\quad(k\in\mathbb N),
 \qquad R_t(A)\geq1\quad(t<0).
\]
It remains to show that every value allowed by these inequalities is attained.

Let $p\in\mathbb R\setminus\{0,1,2,\ldots\}$ and choose a positive integer $m>p$. Let $J$ be the $(m+1)\times(m+1)$ matrix with ones on the first superdiagonal and zeros elsewhere. For $s\geq0$, put $B_s=I+sJ$. Since $\sigma(B_s)=\{1\}$ and $J^{m+1}=0$, Taylor's formula at $1$ gives
\begin{equation}\label{eq:binomial}
 B_s^p=\sum_{j=0}^m\binom pj s^jJ^j,\qquad
 \binom pj=\frac{p(p-1)\cdots(p-j+1)}{j!}\quad(j\geq1),\qquad
 \binom p0=1.
\end{equation}
Indeed, the difference between $z^p$ and its Taylor polynomial of degree $m$ is $(z-1)^{m+1}g(z)$ for some $g$ holomorphic near $1$. Thus \eqref{eq:binomial} holds for every $s\geq0$, irrespective of $\norm{sJ}$.

Since $p$ is neither zero nor a positive integer, the coefficient of $s^m$ in \eqref{eq:binomial} is nonzero. In norm,
\[
 s^{-m}B_s^p\longrightarrow\binom pm J^m,\qquad
 s^{-1}B_s\longrightarrow J\qquad(s\to\infty).
\]
Consequently,
\begin{equation}\label{eq:asymptotic}
 \lim_{s\to\infty}s^{p-m}R_p(B_s)
 =\frac{\abs{\binom pm}\w(J^m)}{\w(J)^p}>0.
\end{equation}
As $m>p$, it follows that $R_p(B_s)\to\infty$. The function $s\mapsto R_p(B_s)$ is continuous on $[0,\infty)$ and $R_p(B_0)=1$. Hence every value in $[1,\infty)$ is attained.

Now let $t>0$ with $1/t\notin\mathbb N$. Taking $p=1/t$ in the preceding argument, put $A_s=B_s^p$. Then $\sigma(A_s)=\{1\}$. In a neighborhood of $1$, we have $|p\arg z|<\pi$ and hence
\[
 \operatorname{Log}(z^p)=p\operatorname{Log}z,\qquad (z^p)^t=z.
\]
By the holomorphic functional calculus, $A_s^t=B_s$. Therefore,
\begin{equation}\label{eq:dualratio}
 R_t(A_s)=\frac{\w(B_s)}{\w(B_s^p)^t}
 =R_p(B_s)^{-t}\longrightarrow0.
\end{equation}
Since $R_t(A_0)=1$, continuity gives every value in $(0,1]$. This proves \eqref{eq:range} and both equivalences. Finally, if $C$ is any of the matrices used above, then $\sigma(C)=\sigma(C^t)=\{1\}$, so $\w(C),\w(C^t)\geq1$. Thus $R_t(C\oplus I)=R_t(C)$, which proves the assertion for any fixed infinite-dimensional Hilbert space.
\end{proof}

For $1/2<t<1$, we have $1<1/t<2$ and may take $m=2$ in \eqref{eq:dualratio}. Thus matrices of order three suffice to show that no positive constant $c_t$ can satisfy $\w(A^t)\geq c_t\w(A)^t$ under \eqref{eq:cut} alone. We give an explicit example.

\begin{example}\label{ex:two-thirds}
Let
\[
 A=\begin{pmatrix}1&72&864\\0&1&72\\0&0&1\end{pmatrix}.
\]
Since $(A-I)^3=0$, we have
\[
 A^{2/3}=I+\tfrac23(A-I)-\tfrac19(A-I)^2
 =\begin{pmatrix}1&48&0\\0&1&48\\0&0&1\end{pmatrix}.
\]
For $x=(1,0,1)^{\mathsf T}/\sqrt2$, we obtain
\[
 \w(A)\geq\ip{Ax}{x}=433>343=49^{3/2}
 \geq\norm{A^{2/3}}^{3/2}\geq\w(A^{2/3})^{3/2},
\]
where $\norm{A^{2/3}}\leq1+48$ since the shift has norm one. Thus $\w(A^{2/3})<\w(A)^{2/3}$. Here $\sigma(A)=\{1\}$, but $\ip{Ay}{y}=-431$ for $y=(1,0,-1)^{\mathsf T}/\sqrt2$.
\end{example}

\begin{remark}
Both equivalences in Theorem~\ref{thm:spectral} remain valid if we consider only diagonalizable matrices with distinct positive eigenvalues. Indeed, let $C$ be any of the upper triangular matrices of order $n$ used in \eqref{eq:asymptotic} or \eqref{eq:dualratio}. Then
\[
 C_\varepsilon=C+\varepsilon\operatorname{diag}(1,2,\ldots,n),\qquad \varepsilon>0,
\]
has distinct positive eigenvalues. For each fixed $C$, the holomorphic functional calculus gives $C_\varepsilon^t\to C^t$ as $\varepsilon\downarrow0$. Hence $R_t(C_\varepsilon)\to R_t(C)$. Choosing first $s$ and then $\varepsilon$ shows that the unboundedness in \eqref{eq:asymptotic} and the zero infimum in \eqref{eq:dualratio} persist in this class.
\end{remark}

We conclude by discussing equality in \eqref{eq:negative}. In \cite[Corollary 1]{Stampfli}, it was shown that an invertible operator $T$ satisfying $\w(T)\leq1$ and $\w(T^{-1})\leq1$ is unitary. For negative integral powers the equality case was obtained in \cite[Theorem 3.9]{CL}. See also \cite{AL} for operator radii. The integral case also gives the result for rational $t=-m/n$, $m,n\in\mathbb N$. Indeed, equality in \eqref{eq:negative} implies
\[
 \w(A)^{-m}\leq\w(A^{-m})=\w((A^t)^n)\leq\w(A^t)^n=\w(A)^{-m}.
\]
The following proof applies to every negative real exponent.

\begin{theorem}\label{thm:negative}
Let $A\in\B$ satisfy $\sigma(A)\cap(-\infty,0]=\varnothing$, and let $t<0$. Then
\[
 \w(A^t)=\w(A)^t
 \quad\Longleftrightarrow\quad
 A=rU\quad\text{for some }r>0\text{ and some unitary operator }U\in\B.
\]
\end{theorem}

\begin{proof}
If $A=rU$ as above, the spectral theorem gives $\w(A^t)=r^t=\w(A)^t$. Conversely, assume equality, put $s=-t>0$ and let $T=A/\w(A)$. Since positive scalar multiples preserve the principal branch, we have
\[
 \w(T)=\w(T^{-s})=1.
\]
By \eqref{eq:classical}, $\norm{T^n}\leq2$ and $\norm{(T^{-s})^n}\leq2$ for all $n\in\mathbb N$. For $k=\lceil n/s\rceil$, we have $0\leq sk-n<s$. Using $T^u=\exp(u\operatorname{Log}T)$, we obtain
\[
 T^{-n}=(T^{-s})^kT^{sk-n},\qquad
 \norm{T^{-n}}\leq2\max_{0\leq u\leq s}\norm{T^u}.
\]
Thus $\sup_{n\in\mathbb Z}\norm{T^n}<\infty$. By \cite[Theorem I]{SN}, there exist an invertible $X\in\B$ and a unitary $V\in\B$ such that $T=XVX^{-1}$. Since $\sigma(V)=\sigma(T)$ avoids $(-\infty,0]$, the operator $K=-i\operatorname{Log}V$ is self-adjoint, $\sigma(K)\subset(-\pi,\pi)$ and
\[
 T=Xe^{iK}X^{-1},\qquad T^{-s}=Xe^{-isK}X^{-1}.
\]

For $\theta\in\mathbb R$, let $D=I-e^{-i\theta}T$ and $F=I-e^{is\theta}T^{-s}$. Then $\operatorname{Re}D\geq0$ and $\operatorname{Re}F\geq0$. Let $E$ be the spectral projection of $K$ corresponding to a Borel interval contained in $[\theta-\delta,\theta+\delta]$, where $\delta>0$. For $y\in E\mathcal H$, put $x=Xy$ and $\kappa=\norm{X}\norm{X^{-1}}$. Taylor's formula gives
\[
 |1-e^{ih}|\leq |h|,\qquad
 \abs{s(1-e^{ih})+1-e^{-ish}}\leq\tfrac12s(1+s)h^2,\qquad h\in\mathbb R.
\]
Applying the spectral theorem with $h=\lambda-\theta$, we obtain
\begin{align*}
 \max\{\norm{Dx},\norm{(T^{-1}-e^{-i\theta}I)x}\}&\leq\kappa\delta\norm{x},\\
 \norm{(sD+F)x}&\leq\tfrac12\kappa s(1+s)\delta^2\norm{x}.
\end{align*}
Let $H=\operatorname{Re}D$. As $0\leq H\leq2I$ and $\operatorname{Re}F\geq0$, it follows that
\[
 \norm{Hx}^2\leq2\ip{Hx}{x}
 \leq\frac{2}{s}\operatorname{Re}\ip{(sD+F)x}{x}
 \leq\kappa(1+s)\delta^2\norm{x}^2.
\]
Since $D^*=2H-D=-e^{i\theta}(T^*-e^{-i\theta}I)$, we obtain
\begin{equation}\label{eq:localunitary}
 \norm{(T^*-T^{-1})x}
 \leq\norm{D^*x}+\norm{(T^{-1}-e^{-i\theta}I)x}
 \leq C\delta\norm{x},
\end{equation}
where $C=2\sqrt{\kappa(1+s)}+2\kappa$ is independent of the interval.

Finally, partition $[-\pi,\pi)$ into $N$ disjoint intervals of equal length, and denote the corresponding spectral projections of $K$ by $E_1,\ldots,E_N$. Applying \eqref{eq:localunitary} with $\delta=\pi/N$ and $\theta$ the midpoint of each interval, we obtain, for every $y\in\mathcal H$,
\[
 \norm{(T^*-T^{-1})Xy}
 \leq\frac{C\pi}{N}\sum_{j=1}^N\norm{XE_jy}
 \leq\frac{C\pi\norm{X}}{\sqrt N}\norm{y},
\]
since $\sum_{j=1}^N\norm{E_jy}^2=\norm{y}^2$. Letting $N\to\infty$, we get $T^*=T^{-1}$, as required.
\end{proof}

To summarize, the reverse power inequality holds for every bounded accretive operator when $0<t\leq1$ and, assuming invertibility, for every $t\leq1$. Under \eqref{eq:cut} alone, the only positive exponents for the reverse inequality are the reciprocals of positive integers. The usual power inequality holds under \eqref{eq:cut} alone exactly for nonnegative integers. Corollary~\ref{cor:large} gives a sufficient condition for nonintegral $t>1$.

\section*{Declarations}

\noindent\textbf{Conflict of interest.}

The authors declare that they have no conflicts of interest.

\medskip

\noindent\textbf{Funding.}

The authors received no specific funding for this work.

\medskip

\noindent\textbf{Data availability.}

No datasets were generated or analyzed during the current study.

\medskip

\noindent\textbf{Author contributions.}

The authors contributed to the conception of the work, the development
of the mathematical results, the proofs, and the preparation of the
manuscript. All authors have read and approved the final version
of the manuscript.

\section*{Declaration of generative AI and AI-assisted technologies in the writing process}

During the preparation and revision of this manuscript, the authors
used OpenAI ChatGPT for language editing, \LaTeX{} formatting,
structural organization, preliminary consistency checks, and assistance
with computations and numerical verification. The authors retained
full control over the mathematical development, analysis, and
presentation of the results and take full responsibility for the
content of the publication.

\end{document}